\documentclass{article}
\usepackage{amsmath}
\usepackage{amsfonts}
\usepackage{amssymb}
\usepackage{amsthm}
\usepackage{url}
\usepackage[all]{xy}
\usepackage{dsfont}
\usepackage{graphicx}
\usepackage{caption}
\usepackage{subcaption}
\usepackage{comment} 
\usepackage{stmaryrd}
\usepackage{hyperref}
\usepackage{todonotes}
\usepackage{color}
\usepackage{enumerate,tikz-cd}
\usepackage{fixltx2e}
\usepackage{MnSymbol}
\usepackage{comment}
\usepackage{mathtools}
\allowdisplaybreaks

\numberwithin{equation}{section}

\newtheorem{proposition}{Proposition}[section]
\newtheorem{lemma}[proposition]{Lemma}
\newtheorem{theorem}[proposition]{Theorem}
\newtheorem{corollary}[proposition]{Corollary}

\theoremstyle{definition}

\DeclareMathOperator{\Tr}{Tr}

\renewcommand{\epsilon}{\varepsilon}

\renewcommand{\phi}{\varphi}

\newcommand\FS{\mathrm{FS}}
\newcommand\Conv{\mathrm{Conv}}

\newcommand\mi{^{-1}}
\newcommand\vol{\mathrm{vol}}

\newcommand\rea[1]{\textcolor{orange}{#1}}
\newcommand\bsni{\bigskip\noindent}

\newcommand\bbc{\mathbb{C}}

\newcommand\bbp{\mathbb{P}}

\newcommand\bbr{\mathbb{R}}

\newcommand{\cF}{\mathcal{F}}
\newcommand\cG{\mathcal{G}}

\newcommand\cN{\mathcal{N}}
\newcommand\cO{\mathcal{O}}

\newcommand{\norm}[1][\cdot]{\left\|#1\right\|}

\newcommand\triv{{\mathrm{triv}}}

\newcommand\field{{\mathrm{k}}}

\renewcommand\Tr{{\mathrm{Tr}}}

\title{Toric flats in spaces of filtrations on section rings}
\author{Rémi Reboulet}

\begin{document}

\maketitle

\begin{abstract}
	For $X$ a normal complex projective variety with a finite surjective map $\pi$ to a toric variety $Y$, and any big linearised line bundle $M$ on $Y$, we show that the space of convex bounded functions on the moment polytope $\Delta(Y,M)$ embeds isometrically into the space of filtrations of $\pi^*M$ on $X$. In particular, any sufficiently ample line bundle on a normal $X$ has an infinite-dimensional flat in its space of filtrations, isometric to convex bounded functions on the simplex, using the map to projective space given by sections without common zeroes.% This generalises the construction of toric filtrations to non-toric varieties, and as a special case recovers the non-Archimedean analogue of finite-dimensional flats constructed by Darvas--McCleerey in the space of Kähler metrics.
\end{abstract}

\tableofcontents

\section*{Introduction.}

\paragraph{Overview.} Given $X$ a complex projective variety and $L$ a big line bundle on $X$, a driving motivation in the study of the space $\cN(L)$ of bounded graded filtrations (or equivalently, of bounded graded norms) on the section ring of $L$, is that it provides a non-Archimedean analogue of the space of bounded positive metrics on $L$ \cite{reb:1}, and in fact can be seen as its boundary at infinity (\cite{finski:dp,reb:asympt_na}). Thus, the study of the geometry of $\cN(L)$ is intrinsically interesting, and also gives insight into the geometry of this space of positive metrics.

It is known that, with respect to various metric structures resembling the ones introduced by Darvas in the Archimedean case \cite{dar:mabuchi}, the space $\cN(L)$ is \textit{non-positively curved} \cite{bou:icm,reb:2,reb:asympt_na}. The analogous result is also known for the space of positive metrics \cite{chensun:quanti,dar:mabuchi,chencheng:iiiexistence}.

A natural question is then whether one can detect \textit{flat} subsets of $\cN(L)$. It is known by \cite{reb:2,blxz} that one-dimensional flats, i.e.\ geodesics (and geodesic rays \cite{reb:asympt_na}) exist, building on ideas of Phong--Sturm \cite{ps:geodesics} and Berndtsson \cite{berndt:prob}. In the space of Kähler metrics, Chen \cite{chen:geodesics} proved existence of geodesics with respect to the Mabuchi distance \cite{mabuchi}, and Donaldson \cite{donaldson:symmetric} suggested there should exist more general flats associated to solutions of Wess--Zumino--Witten or harmonic equations, which was also conjectured in the non-Archimedean setting by Codogni \cite{codogni:tits}.

Additionally, toric line bundles on toric varieties naturally admit infinite-dimensional flats in their spaces of filtrations and metrics, which are isometric to the spaces of (bounded) convex functions on their moment polytopes.

Three results in that direction stand out since. The first was proven by the author and Witt Nyström in \cite{reb:wn}, where infinite-dimensional flats are constructed in the space of filtrations and of metrics on arbitrary ample line bundles, isometric to the space of \textit{decreasing} convex functions on the (one-dimensional) support of the Duistermaat--Heckman measure of a filtration. 

The second is proven by Wu \cite{wu:flats1,wu:flats2} (see also \cite{reb:3} in one dimension), which gives solutions to Wess--Zumino--Witten and harmonic-type equations for embeddings of domains of $\bbc^n$ into the space of Kähler metrics. Those results should give finite-dimensional flats in the spirit of those conjectured by Donaldson. We also note that the article \cite{finski:wzw} develops a(n obstructed) theory for embeddings from \textit{compact Kähler manifolds} into spaces of Kähler metrics instead.

Lastly, in a different direction, Darvas--McCleerey \cite{dar:mccleerey} construct $\dim X$-dimensional flats in the space of positive metrics on an ample line bundle $L$, associated to the data of $n+1$ sections without common zeroes. The flats so constructed are isometric to the whole finite-dimensional Euclidean space; whereas the flats in \cite{reb:wn}, for example, are cones in an infinite-dimensional space.

Our purpose in this article is to provide a vast generalisation of both the toric story, and the Darvas--McCleerey flats, in the non-Archimedean setting. Namely, we prove the following:

\bsni \textbf{Main Theorem.} Let $X$ be a normal complex projective variety of dimension $n$. Suppose that there exists a normal projective toric variety $Y$ of dimension $n$ and a big toric line bundle $M$ on $Y$, together with a finite surjective morphism $\pi:X\to Y$. Let $L:=\pi^*M$. Then, for all $p\in [1,\infty)$, there is an isometric embedding
$$(\mathrm{Conv}_{b}(\Delta(Y,M)),L^p(\mu_\Delta))\hookrightarrow (\cN(L),d_p).$$
Here, $\mathrm{Conv}_{b}$ denotes the set of \textit{bounded convex functions}; $\Delta(Y,M)$ is the moment polytope, and $\mu_\Delta$ the normalised Lebesgue measure on it; $\cN(L)$ is the space of filtrations on $L$, and $d_p$ is the (non-Archimedean) Darvas distance as introduced below.

\bsni \textbf{Corollary.} Let $X$ be a normal complex projective variety and $L$ an ample line bundle on $X$. The data of any $(n+1)$-uple of sections of $L$ without common zeroes induces an embedding
$$(\mathrm{Conv}_{b,0}(\Delta_n),L^p)\hookrightarrow (\cN(L),d_p)$$
with $\Delta_n$ the simplex. 

\bigskip Inside this infinite-dimensional flat, taking a certain family of affine functions on the simplex allows us to recover the non-Archimedean analogue of the finite-dimensional flats of \cite{dar:mccleerey}.

\paragraph{Outline of the construction.} On the variety $(Y,M)$, any convex function $f$ normalised to $\max_\Delta f=0$ induces a toric filtration by simply setting 
$$\cF_f^\lambda H^0(Y,kM):=\mathrm{Span}_\bbc \{ t_{k,\alpha},\,-kf(\alpha/k)\geq \lambda\},$$
with $t_{k,\alpha}$ a graded basis of the toric algebra $R(Y,M)$. The question is then to find a "canonical" way to extend this filtration to $R(X,L)$, which one can do very naturally by setting
$$\cF_f^\lambda R(X,L)=\left(\pi^*\cF_f^\lambda R(Y,M)\right)\cdot R(X,L).$$
It is rather clear that this gives a genuinely graded filtration; the isometry proof uses a point-counting argument to compute the joint spectral measure (in the sense of \cite{blxz}) of the filtrations induced by some $f,g$ as a pushforward of $\mu_\Delta$ by $(-f,-g)$. This argument requires the construction of injections of each $H^0(X,kL)$ from and into the $\deg \pi$-th direct sum of $H^0(Y,(k\pm d)M)$ for large enough $d$, which must then be shown to be contracting with respect to the direct sums of the toric norms.

\paragraph{Acknowledgements.} The author thanks Tamás Darvas for comments on a preliminary version of this manuscript.

\paragraph{AI usage statement and a personal history of the problem.} This article grew out of explorations, with AI, on how to generalise the results in \cite{reb:wn,reb:asympt_na}. Dating back to his PhD, the author has been trying to solve the problem of constructing infinite-dimensional flats in the space of bounded graded norms, generalising the toric picture. An ideal result, which was also suggested by David Witt Nyström (at least its Archimedean counterpart), is as follows: finding an isometric embedding of the space of bounded convex functions on the Okounkov body of $(X,L)$ into the space of bounded graded norms on $L$.

A naive construction goes as follows. One can indeed construct a norm in each degree $k$ by picking it to be orthogonal along a basis of Chebyshev sections $s_{k,\alpha}$ with $(k,\alpha)$ in the Okounkov semigroup, with value
$$\norm[s_{k,\alpha}]_{k,f}:=e^{kf(\alpha/k)}.$$
One would hope convexity to suffice to prove submultiplicativity, but a quick computation attempting to prove this shows this is not true. This was bypassed in \cite{reb:wn} by assuming a decreasing hypothesis on $f$ (along the Okounkov semigroup with respect to a given monomial order). In general, AI found a counterexample to submultiplicativity using non-decreasing $f$. No similar constructions appear to work. The norm obtained in this way becomes submultiplicative on the reduction induced by the Okounkov valuation, but the class of such norms contains submultiplicative norms as a closed subset, hence is "too large" to provide a satisfying result.

The AI was prompted about what a best possible result would then look like, and suggested what in essence is the main construction in this article, that is: to construct a norm from a Noether normalisation. The author noticed this could be more digestibly stated in terms of a finite map to projective space, which would both make the simplex appear, allowing to generalise the proof to maps to polarised toric varieties; and give the non-Archimedean analogue of the results of \cite{dar:mccleerey} by picking sections without common zero. The construction suggested by the AI was also much reworked and simplified (it initially involved optimising minima of $f$ on special subdivisions of the polytope; this turned out to be unnecessary).

The AI's initial proof strategy for isometry was also discarded for a more familiar and "standard" (as well as shorter) point-counting argument suggested by the author, involving the joint measure of \cite{blxz}. AI was still useful in technical details of that proof.

The author has written the entirety of this article himself. In terms of proofreading, AI has checked the article for typos, notational inconsistencies, and mathematical correctness; it has not been used for English text writing or correction.

\section{Preliminaries.}

\subsection{Norms on a finite-dimensional vector space.}

Let $V$ be a finite dimensional $\field$-vector space of dimension $d$. We let the trivial absolute value, equal to $1$ on $\field^\times$, be denoted by $|\cdot|_0$. 

We define $\cN(V)$ to be the set of $|\cdot|_0$-homogeneous norms on $V$ satisfying the ultrametric inequality $\norm[v+w]\leq \max(\norm[v],\norm[w])$. We will call those simply (non-Archimedean) \textit{norms}. It contains the \textit{trivial norm} equal to $1$ on $V-\{0\}$.

Norms on $V$ are in bijection with (bounded, piecewise constant, nonincreasing, left-continuous) filtrations of $V$ through

$$\cF^\lambda_{\norm} V=\{v\in V,\,\norm[v]\leq e^{-\lambda}\},\quad \norm[v]_\cF=e^{-\sup\{\lambda\in \bbr,\,v\in \cF^\lambda V\}}.$$

If $W$ is another finite dimensional vector space, and $\norm_V\in \cN(V)$, $\norm_W\in \cN(W)$, the \textit{direct sum} $\norm_V\oplus \norm_W\in \cN(V\oplus W)$ to equal $\max(\norm[v]_V,\norm[w]_W)$ for all $v+w\in V\oplus W$.

A basis $(v_i)_i$ of $V$ is said to be \textit{orthogonal} for $\norm\in \cN(V)$ if $\norm=\bigoplus_i \norm|_{\langle v_i\rangle_\field}$, that is: for all $v=\sum_i c_i v_i$,
$$\norm[v]=\max_i |c_i|_0\norm[v_i].$$
Any norm in $\cN(V)$ admits an orthogonal basis, and furthermore any two norms admit a jointly orthogonal basis \cite[Proposition 1.14]{boueri}. 

One can fully characterise a norm by the data of an orthogonal basis for it, and the values it takes along that basis. Conversely, given a basis $(v_i)_i$ and $\alpha\in \bbr^d$, setting
$$\norm[\sum_i c_i v_i]:=\max_i |c_i|_0 e^{\alpha_i}$$
defines a norm. We note that a norm admits an ortho\textit{normal} basis if and only if it equals the trivial norm.

Let $\norm,\norm'\in \cN(V)$. We can as above pick a basis $(v_i)_i$ of $V$ that is orthogonal for each of them. We define their \textit{relative successive minima} to be the set of $d$ real numbers
$$\lambda_i(\norm,\norm'):=\log\frac{\norm[v_i]'}{\norm[v_i]}$$
taken to be in decreasing order and with multiplicities. We then define
\begin{align*}
	d_p(\norm,\norm')^p &:= d\mi \sum_i |\lambda_i(\norm,\norm')|^p,\, p\in [1,\infty).
\end{align*}
As shown in \cite[Section 3]{boueri}, the $d_p$ for $p\in[1,\infty)$ define (equivalent) distances on $\cN(V)$. Those distances can be understood as $L^p$-distances with respect to the \textit{relative spectral measure}
\begin{equation}
\sigma(\norm,\norm'):=d\mi\sum_i\delta_{\lambda_i(\norm,\norm')}
\end{equation}
on $\bbr$. As in \cite{blxz}, we can also define the \textit{joint measure}
\begin{equation}\label{eq:jointmeasure}
	\nu(\norm,\norm'):=d\mi \sum_i \delta_{(-\log\norm[v_i],-\log\norm[v_i]')}
\end{equation}
on $\bbr^2$, so that in particular,
\begin{equation}\label{eq:jointmeasurepushfwd}
	\sigma(\norm,\norm')=(x-y)_*\nu(\norm,\norm').
\end{equation}
Note that, if $\cF$ is the filtration is associated with $\norm$ and $\cG$ with $\norm'$, for any $(x,y)\in\bbr^2$, we have that
\begin{equation}\label{eq:jointmeasurecalc}
	\nu(\norm,\norm')([x,\infty)\times [y,\infty)) = d\mi \dim(\cF^x V\cap \cG^y V),
\end{equation}
hence $\nu(\norm,\norm')$ is in fact basis-independent.

\subsection{Norms on a section algebra.}

Let now $L$ be a big line bundle on a normal complex projective variety $X$. We define a \textit{norm} (or \textit{graded norm}) on $L$ to be the data of a sequence $\norm_\bullet$ of norms $\norm_k\in \cN(H^0(X,kL))$ which is submultiplicative for multiplication of sections, i.e.\ for any $s_k\in H^0(X,kL)$, $s_\ell\in H^0(X,\ell L)$,
$$\norm[s_k\cdot s_\ell]_{k+\ell}\leq \norm[s_k]_k\norm[s_\ell]_\ell.$$
We say a norm $\norm_\bullet$ on $L$ is \textit{bounded} if there exists $C>0$ with, for all $k$, all $s\in H^0(X,kL)-\{0\}$,
$$e^{-Ck}\leq \norm[s]_k\leq e^{Ck}.$$
We will write the set of \textit{bounded norms} on $L$ as $\cN(L)$.% We may more generally define the set $\cN(V_\bullet)$ of bounded norms on a graded linear series $V_\bullet\subseteq R(X,L)$, so that $\cN(R(X,L))=\cN(L)$.

In terms of filtrations, the submultiplicativity condition is equivalent to the fact that, for any nonnegative integers $k,\ell$ and $\lambda,\mu\in\bbr$,
$$\cF^\lambda H^0(X,kL)\cdot \cF^\mu H^0(X,\ell L) \subseteq \cF^{\lambda+\mu}H^0(X,(k+\ell)L),$$
and the boundedness condition asks that there exists $C>0$ such that $\cF^{\lambda} H^0(X,kL)$ is $H^0(X,kL)$ for $\lambda\leq -Ck$ and $\{0\}$ for $\lambda\geq Ck$.

Equidistribution results of Chen--Maclean \cite{cmac} (building on Boucksom--Chen \cite{bchen}, see also \cite[Theorem 3.3]{bj:kstab1} whose arguments adapt directly to the big case	) then show that if $\norm_\bullet,\norm'_\bullet\in\cN(L)$, the weak limit
$$\sigma(\norm_\bullet,\norm'_\bullet):=\lim_k k\mi_* \sigma(\norm_k,\norm'_k)$$
exists and is compactly supported; we call it the \textit{relative spectral measure} of the two norms. In particular, for all $p\in [1,\infty)$, the limit
\begin{align*}
	d_p(V_\bullet;\norm_\bullet,\norm'_\bullet)&:=\lim_{k\to\infty} k\mi d_p(V_k;\norm_k,\norm'_k)
\end{align*}
exists, and defines a pseudometric on $\cN(L)$, with 
$$d_p(\norm_\bullet,\norm'_\bullet)=0 \Leftrightarrow d_q(\norm_\bullet,\norm'_\bullet)=0$$
for all $p,q\in [1,\infty)$. Thus any two bounded graded norms at zero asymptotic $d_p$ pseudodistance for any (hence all) $p$ will be called \textit{asymptotically equivalent}.

\section{Isometric flat embedding.}

\subsection{Setup.}

Suppose $\pi:X\to Y$ is a finite surjective map with $X$ complex projective normal, $Y$ complex projective normal toric. Let $M$ be a big linearised line bundle on $Y$, and set $L:=\pi^*M$, which we note is big. Finally, let $\delta:=\deg(\pi)$. 

Let $\Lambda$ be the character lattice, and let $\Delta:=\Delta(Y,M)\subset \Lambda_\bbr$ be the associated (possibly rational) moment polytope as in \cite[(4.3.2)]{book:cox}, so that
\begin{equation}
	H^0(Y,kM)=\bigoplus_{\alpha\in k\Delta\cap\Lambda} \bbc t_{k,\alpha}.
\end{equation}
Here, we have picked $t_{k,\alpha}$ a multiplicative basis of toric sections, i.e.\ $t_{k,\alpha}t_{\ell,\beta}=t_{k+\ell,\alpha+\beta}$.

We now recall the definition of the trace map: given $s\in H^0(X,kL)$, over a general fibre of $\pi$, we define
\begin{equation}\label{eq:trace}
	\Tr_\pi(s)(y)=\sum_{x\in \pi\mi(y)} s(x),
\end{equation}
extended regularly over $Y$ by normality. This then defines a linear map
$$\Tr_\pi:H^0(X,kL)\to H^0(Y,kM).$$
We record the following technical lemma for later use.
\begin{lemma}\label{lem:rank} For $d$ large and divisible enough, there exist sections $s_1,\dots,s_\delta\in H^0(X,dL)$ such that for general $y\in Y$, writing $\pi\mi(y)=(x_1,\dots,x_\delta)$, we have
$$\det\left[s_i(x_j)\right]_{1\leq i,j \leq \delta}\neq 0.$$
\end{lemma}
\begin{proof}
Pick $d$ large, and write $dL = A+D$ with $A$ ample, $E$ effective. Pick also $y\in Y- \pi(\mathrm{Supp}(D))$ with $\pi\mi(y)$ reduced. By Serre vanishing, for $e>>0$, the restriction map
$$H^0(X,deA)\to H^0(\pi\mi(y),deA|_{\pi\mi(y)})$$
is surjective. Multiplying by the canonical section of $deD$ then shows 
$$H^0(X,deL)\to H^0(\pi\mi(y),deL|_{\pi\mi(y)})$$
is also surjective. Pick a basis of $H^0(\pi\mi(y),deL|_{\pi\mi(y)})$ and let $(s_1,\dots,s_\delta)$ be its lift. Then it gives the desired basis by lower semicontinuity of the rank, giving openness.
\end{proof}

\subsection{Construction of a graded norm.}

We define $\Conv_{b,0}(\Delta)$ to be the set of bounded convex functions $f$ on $\Delta$ with $\max_\Delta f=0$. For $f\in \Conv_{b,0}(\Delta)$, first define a filtration on $R(Y,M)$ by
\begin{equation}
	\cF_f^\lambda H^0(Y,kM):=\mathrm{Span}_\bbc \{ t_{k,\alpha},\,-kf(\alpha/k)\geq \lambda\},
\end{equation}
whose associated norm is given by
\begin{equation}
	\norm[\sum c_\alpha t_{k,\alpha}]^Y_{k,f}:=\max_\alpha |c_\alpha|_0 e^{kf(\alpha/k)}.
\end{equation}
Note it is clearly submultiplicative, by convexity of $f$, since for any $k,\ell$, $\alpha,\beta$,
$$-(k+\ell)f\left(\frac{\alpha+\beta}{k+\ell}\right)\geq -kf(\alpha/k)-\ell f(\alpha/\ell).$$ 
We then define
\begin{equation}
\cF_f^\lambda H^0(X,kL):=\sum_{j=0}^k \left(\pi^*\cF_f^{\lambda}H^0(Y,jM)\right)\cdot H^0(X,(k-j)L),
\end{equation}
or more clearly,
$$\cF_f^\lambda R(X,L)=\left(\pi^*\cF_f^\lambda R(Y,M)\right)\cdot R(X,L).$$
A simple computation then shows that its associated norm $\norm_{\bullet,f}$ satisfies, for $s\in H^0(X,kL)$,
\begin{equation}\label{eq:defnorm}
\norm[s]_{k,f}:=\min_{s=\sum_i (\pi^*y_i)\cdot s_i} \max_i \norm[y_i]^Y_{j_i,f},
\end{equation}
with the minimum taken over decompositions of $s$ with $y_i\in H^0(Y,j_i M)$, $s_i\in H^0(X,(k-j_i)L)$. In particular, we have
\begin{equation}\label{eq:comp}
\norm[\pi^* t_{k,\alpha}]_{k,f}\leq \norm[t_{k,\alpha}]_{k,f}^Y = e^{kf(\alpha/k)},
\end{equation}
and
\begin{equation}\label{eq:comp2}
\norm[s]_{k,f}\leq 1
\end{equation}
for all $s\in H^0(X,kL)$, using that $s=\pi^*1\cdot s$ with $1\in H^0(Y,\cO_Y)$ and $\norm[1]_{0,f}^Y=1$. 

\begin{proposition}The sequence $\norm_{\bullet,f}$ defines a bounded graded norm on $L$.
\end{proposition}
\begin{proof}
It is clear from definition that this sequence is bounded with constant $C=\norm[f]_{\infty,\Delta}$. It then suffices to show the filtration on $R(X,L)$ is graded. Pick $s\in \cF^\lambda_f H^0(X,kL)$, and write $s=\sum_i (\pi^*y_i)\cdot s_i$, $y_i\in \cF^\lambda_f H^0(Y,j_i M)$, $s_i\in H^0(X,(k-j_i)L)$. Likewise, pick $s' \in \cF^\mu_f H^0(X,\ell L)$, $s'=\sum_i (\pi^* y'_i)\cdot s'_i$, $y'_i\in \cF_f^\mu H^0(Y,j'_i M)$, $s'_i\in H^0(X,(\ell-j'_i)L)$. For each product appearing in $s\cdot s'$, we have
\begin{align*}
	(\pi^*y_i)\cdot s_i\cdot (\pi^*y'_i)\cdot s'_i &= (\pi^*(y_i\cdot y'_i))\cdot (s_i\cdot s'_i) \\
	&\in \left(\pi^*\cF^{\lambda+\mu}_f H^0(Y,(j_i+j'_i)M)\right)\cdot H^0(X,(k+\ell-j_i-j_i')L)\\
	&\subseteq \cF^{\lambda+\mu}_f H^0(X,(k+\ell)L),
\end{align*}
hence $s\cdot s'\in \cF^{\lambda+\mu}_f H^0(X,(k+\ell)L)$. Here, we have used that the filtration $\cF^\lambda R(Y,M)$ is itself graded. This concludes the proof. 
\end{proof}
Note \eqref{eq:defnorm} shows $\norm_{\bullet,f}$ is in fact the quotient algebra norm induced on $R(X,L)$ by
\begin{align*} 
(R(Y,M),\norm_{\bullet,f}^Y)\otimes (R(X,L),\norm_{\bullet,\triv}) &\to R(X,L),\\
y\otimes s&\mapsto (\pi^*y)\cdot s.
\end{align*}

We note the following for later use.
\begin{lemma}\label{lem:tracefiltr}For all $f\in \Conv_{b,0}(\Delta)$, we have
$$\norm[\Tr_\pi(s)]_{k,f}^Y\leq \norm[s]_{k,f},$$
and
$$\norm[\Tr_\pi(\pi^*t)]_{k,f}^Y=\norm[t]_{k,f}^Y.$$
\end{lemma}
\begin{proof}
Note that $\Tr_\pi((\pi^*t) s)=t\cdot \Tr_\pi(s)$. Thus
\begin{align*}
\Tr_\pi(\cF^\lambda_f H^0(X,kL)) &= \Tr_\pi\left(\sum_{j=0}^k \left(\pi^*\cF_f^{\lambda}H^0(Y,jM)\right)\cdot H^0(X,(k-j)L)\right)\\
&\subseteq \sum_{j=0}^k \cF^\lambda_f H^0(Y,jM)\cdot H^0(Y,(k-j)M)\\
&\subseteq \cF^\lambda_f H^0(Y,kM),
\end{align*}
where we have used that $H^0(Y,(k-j)M)=\cF^0_f H^0(Y,(k-j)M)$. The last equality follows from what we have just proven, and $\Tr_\pi(\pi^*t\cdot 1)=\delta t$.
\end{proof}

Finally, we extend the construction to arbitrary convex bounded functions $f\in \Conv_b(\Delta)$ by setting
\begin{equation}\label{eq:extnorm}
	\norm_{k,f}:=e^{k\max_{\Delta} f}\norm_{k,f-\max_\Delta f}.
\end{equation}
It is clear that this is submultiplicative.

\subsection{Isometry proof.}

We now prove the main theorem from the introduction.

\begin{theorem}\label{thm:main}
For $f,g\in \Conv_{b,0}(\Delta)$,
$$\sigma(\norm_{\bullet,f},\norm_{\bullet,g})=(g-f)_* \mu_\Delta,$$
where $\mu_\Delta$ is the normalised Lebesgue measure on $\Delta$.
\end{theorem}

Before proving the theorem, we first begin with the following construction. Consider $d$ large enough and sections $s_1,\dots,s_\delta\in H^0(X,dL)$ as in Lemma \ref{lem:rank}. Then, one can construct, for all $k>d$, injective maps
\begin{align*}
	\iota^-:H^0(Y,(k-d)M)^{\oplus \delta}&\to H^0(X,kL),\\
	(t_1,\dots,t_\delta)&\mapsto \sum_i (\pi^*t_i)s_i,
\end{align*}
and
\begin{align*}
	\iota^+:H^0(X,kL)&\to H^0(Y,(k+d)M)^{\oplus \delta},\\
	s&\mapsto (\Tr_\pi(s_i\cdot s))_i,
\end{align*}
using the trace defined in \eqref{eq:trace}. In both cases, injectivity follows from the statement of Lemma \ref{lem:rank}.

For any $m$, we equip $\pi^*H^0(Y,mM)^{\oplus \delta}$ with the $\delta$-direct sum of the norms $\pi^*\norm_{m,f}^Y$, that is, we set:
$$\norm[(\pi^*t_1,\dots,\pi^*t_\delta))]_{m,f}^{Y,\oplus \delta}:=\max_i \norm[t_i]^Y_{m,f}.$$
We then have the following.

\begin{lemma}
\begin{equation}
	\norm[\iota^-(t_1,\dots,t_\delta)]_{k,f}\leq \norm[(t_1,\dots,t_\delta)]^{Y,\oplus \delta}_{k-d,f},\quad \norm[\iota^+(s)]^{Y,\oplus \delta}_{k+d,f}\leq \norm[s]_{k,f}. 
\end{equation}
\end{lemma}
\begin{proof}
Using submultiplicativity we have that
\begin{align*}
	\norm[\iota^-(t_1,\dots,t_\delta)]_{k,f}&=\norm[\sum_i (\pi^*t_i)s_i]_{k,f}\\
	&\leq \max_i \norm[(\pi^*t_i)s_i]_{k,f}\\
	&\leq \max_i \norm[\pi^*t_i]_{k-d,f}\norm[s_i]_{d,f}.
\end{align*}
By \eqref{eq:comp} we have $\norm[\pi^*t_i]_{k-d,f}\leq \norm[t_i]_{k-d,f}^Y$. Since $\norm[s_i]_{d,f}\leq 1$ by \eqref{eq:comp2}, we then have
$$\norm[\iota^-(t_1,\dots,t_\delta)]_{k,f}\leq \max_i \norm[t_i]_{k-d,f}^Y=\norm[(t_1,\dots,t_\delta)]_{k-d,f}^{Y,\oplus \delta},$$
as desired. For the second part, we again have using submultiplicativity and Lemma \ref{lem:tracefiltr},
\begin{align*}
\norm[\iota^+(s)]^{Y,\oplus \delta}_{k+d,f}&=\norm[(\Tr_\pi(s_i\cdot s))_i]^{Y,\oplus \delta}_{k+d,f}\\
&=\max_i \norm[\Tr_\pi(s_i\cdot s)]_{k+d,f}^Y\\
&\leq \max_i \norm[s_i\cdot s]_{k+d,f}\\
&\leq \max_i \norm[s_i]_{d,f}\norm[s]_{k,f}\leq \norm[s]_{k,f}.
\end{align*}
This concludes the proof.
\end{proof}

We are now equipped to prove the theorem.

\begin{proof}
Consider the joint measure $\nu_k:=k\mi_*\nu(\norm_{k,f},\norm_{k,g})$ as in \eqref{eq:jointmeasure}. Note that, for $(x,y)\in\bbr^2$, we have
$$\nu_k([x,\infty)\times [y,\infty))=h^0(X,kL)\mi \dim\{s\in H^0(X,kL),\,\norm[s]_{k,f}\leq e^{-kx},\,\norm[s]_{k,g}\leq e^{-ky}\}.$$
Now, for all $\alpha\in (k-d)\Delta\cap\Lambda$, if $$e^{(k-d)f(\alpha/(k-d))}=\norm[t_{k-d,\alpha}]_{k-d,f}^Y\leq e^{-kx},$$ then
$$\norm[\iota^-(0,\dots,0,t_{k-d,\alpha},0,\dots,0)]_{k,f}\leq e^{-kx}$$
by the previous lemma, for all possible permutations, and likewise for $g$. Hence
\begin{align*}&\frac{\delta}{h^0(X,kL)}\#\left\{\alpha\in (k-d)\Delta\cap \Lambda,\,\frac{k-d}{k}\left(-f\left(\frac{\alpha}{k-d}\right),-g\left(\frac{\alpha}{k-d}\right)\right)\in [x,\infty)\times [y,\infty)\right\}\\
&\leq \nu_k([x,\infty)\times [y,\infty)).
\end{align*}
Likewise, suppose $s\in H^0(X,kL)$ satisfies $\norm[s]_{k,f}\leq e^{-kx}$, $\norm[s]_{k,g}\leq e^{-ky}$. Then its image by $\iota^+$ satisfy the same bounds. In particular, any $\beta\in (k+d)\Delta\cap \Lambda$ such that $t_{k+d,\beta}$ appears with a nonzero coefficient in the expansion of $\iota^+(s)$ must satisfy 
$$e^{(k+d)f(\beta/(k+d))}=\norm[t_{k+d,\beta}]_{k+d,f}^Y\leq e^{-kx},$$
and likewise for $g$. Thus, the image of the set of such $s$ by $\iota^+$ is contained in the span of all permutations $(0,\dots,0,t_{k+d,\beta},0,\dots,0)$, where $\beta$ satisfies the inequalities above. Hence also
\begin{align*}&\nu_k([x,\infty)\times [y,\infty))\\
&\leq \frac{\delta}{h^0(X,kL)}\#\left\{\beta\in (k+d)\Delta\cap \Lambda,\,\frac{k+d}{k}\left(-f\left(\frac{\beta}{k+d}\right),-g\left(\frac{\beta}{k+d}\right)\right)\in [x,\infty)\times [y,\infty)\right\}.
\end{align*}
Now, since $\norm_{k,f}\leq 1$ by \eqref{eq:comp2}, multiplying both inequalities by $h^0(X,kL)$ and taking $x=y=0$ shows $h^0(X,kL)\sim \delta\vol(\Delta)k^n$. Thus both inequalities combined yield
\begin{equation}
	\nu_k([x,\infty)\times [y,\infty))\to_{k\to\infty} (-f,-g)_*\mu_\Delta([x,\infty)\times [y,\infty)).
\end{equation}
Thus
\begin{equation}
	k\mi_*\nu_k\rightharpoonup(-f,-g)_* \mu_\Delta.
\end{equation}
Hence, pushing forward by $(x,y)\mapsto x-y$,
\begin{equation}
	k\mi_*\sigma_k(\norm_{k,f},\norm_{g,f})\rightharpoonup (g-f)_*\mu_\Delta
\end{equation}
by \eqref{eq:jointmeasurepushfwd}. Since furthermore $k\mi_*\sigma_k(\norm_{k,f},\norm_{k,g})\rightharpoonup \sigma(\norm_{\bullet,f},\norm_{\bullet,g})$, this concludes the proof.
\end{proof}

The main theorem in the introduction now follows:
\begin{corollary}
For all $p\in [1,\infty)$, there is an isometric embedding
$$(\mathrm{Conv}_{b}(\Delta(Y,M)),L^p(\mu_\Delta))\hookrightarrow (\cN(L),d_p)$$
given by
$$f\mapsto \norm_{\bullet,f}.$$
\end{corollary}
The case of $f$ with $\max_\Delta f\neq 0$ simply follows from the fact that, for $x,y\in\bbr^2$,
\begin{equation}
d_p(e^{x\bullet}\norm_\bullet,e^{y\bullet}\norm'_\bullet) = |x-y|d_p(\norm_\bullet,\norm'_\bullet).
\end{equation}

\subsection{Finite-dimensional flats and the case $Y=\bbp^n$.}

Suppose now $X$ is any projective variety and $L$ is a line bundle on $X$. Suppose also $(s_0,\dots,s_n)$ are sections of $L$ without common zero. Then
$$\pi:x\to [s_0(x):\ldots:s_n(x)]$$
yields a finite cover to $\bbp^n$, and our results apply to $L=\pi^*\cO(1)$. In particular,

\begin{corollary}The data of any $(n+1)$-uple of sections of a line bundle $L$ without common zero on $X$ yields an embedding of $Conv_{b,0}(\Delta_n)$ into $\cN(L)$, with $\Delta_n$ the simplex. %Thus any globally generated line bundle admits an infinite-dimensional flat in its space of filtrations.
\end{corollary}

We can also construct finite-dimensional flats analogous to \cite{dar:mccleerey}, by considering the following family of affine functions on $\Delta_n$.	For any $t\in \bbr^n$, set $\tilde t=(0,t)\in\bbr^{n+1}$, and
$$f_t(x)=\min_{i=0,\dots,n} \tilde t_i - \langle \tilde t,x\rangle,$$
for $x\in \Delta_n$. Then this is a convex bounded function with maximum equal to $0$ on $\Delta_n$, and we obtain a flat isometric to $\bbr^n$ by $t\mapsto \norm_{\bullet,f_t}$. In the notation of \cite{bj:kstab1}, one can in fact see that
$$\FS(\norm_{\bullet,f_t})=\max(\log|s_0|_0,\log|s_1|_0+t_1,\dots,\log|s_n|_0+t_n),$$
exactly analogous to \cite[Equation (4)]{dar:mccleerey}.

\bibliographystyle{alpha}
\bibliography{bib}

\begin{thebibliography}{BLXZ23}

\bibitem[BC11]{bchen}
S{\'{e}}bastien Boucksom and Huayi Chen.
\newblock {Okounkov bodies of filtered linear series}.
\newblock {\em Compos. Math.}, 147(4):1205--1229, 2011.

\bibitem[BE21]{boueri}
S{\'{e}}bastien Boucksom and Dennis Eriksson.
\newblock {Spaces of norms, determinant of cohomology and Fekete points in
  non-Archimedean geometry}.
\newblock {\em Adv. Math.}, 378:107501, 2021.
\newblock 125 pp.

\bibitem[Ber18]{berndt:prob}
Bo~Berndtsson.
\newblock {Probability measures associated to geodesics in the space of
  K{\"{a}}hler metrics}.
\newblock In Michael Hitrik, Dmitry Tamarkin, and Boris Tsygan, editors, {\em
  {Algebraic and analytic microlocal analysis. AAMA, Evanston, Illinois, USA,
  May 14--26, 2012 and May 20--24, 2013. Contributions of the workshops}},
  volume 269 of {\em Springer Proc. Math. Stat.}, pages 395--419. Cham:
  Springer, 2018.

\bibitem[BJ25]{bj:kstab1}
S{\'{e}}bastien Boucksom and Mattias Jonsson.
\newblock {A non-Archimedean approach to K-stability. I: Metric geometry of
  spaces of test configurations and valuations}.
\newblock {\em Ann. Inst. Fourier}, 75(2):829--927, 2025.

\bibitem[BLXZ23]{blxz}
Harold Blum, Yuchen Liu, Chenyang Xu, and Ziquan Zhuang.
\newblock {The existence of the K{\"{a}}hler-Ricci soliton degeneration}.
\newblock {\em Forum Math. Pi}, 11:e9, 2023.
\newblock 28 pp.

\bibitem[Bou18]{bou:icm}
S{\'{e}}bastien Boucksom.
\newblock {Variational and non-Archimedean aspects of the Yau-Tian-Donaldson
  conjecture}.
\newblock In Boyan Sirakov, Paulo~Ney de~Souza, and Marcelo Viana, editors,
  {\em {Proceedings of the international congress of mathematicians 2018, ICM
  2018, Rio de Janeiro, Brazil, August 1--9, 2018. Volume II. Invited
  lectures}}, pages 591--617. Hackensack, NJ: World Scientific; Rio de Janeiro:
  Sociedade Brasileira de Matem{\'{a}}tica (SBM), 2018.

\bibitem[CC21]{chencheng:iiiexistence}
Xiuxiong Chen and Jingrui Cheng.
\newblock {On the constant scalar curvature K{\"{a}}hler metrics. II: Existence
  results}.
\newblock {\em J. Am. Math. Soc.}, 34(4):937--1009, 2021.

\bibitem[Che00]{chen:geodesics}
Xiuxiong Chen.
\newblock {The space of K{\"{a}}hler metrics.}
\newblock {\em J. Differ. Geom.}, 56(2):189--234, 2000.

\bibitem[CLS11]{book:cox}
David~A. Cox, John~B. Little, and Henry~K. Schenck.
\newblock {\em {Toric varieties}}, volume 124 of {\em Grad. Stud. Math.}
\newblock Providence, RI: American Mathematical Society (AMS), 2011.

\bibitem[CM15]{cmac}
Huayi Chen and Catriona Maclean.
\newblock {Distribution of logarithmic spectra of the equilibrium energy}.
\newblock {\em Manuscr. Math.}, 146(3-4):365--394, 2015.

\bibitem[Cod19]{codogni:tits}
Giulio Codogni.
\newblock {Tits buildings and $K$-stability}.
\newblock {\em Proc. Edinb. Math. Soc., II. Ser.}, 62(3):799--815, 2019.

\bibitem[CS12]{chensun:quanti}
Xiuxiong Chen and Song Sun.
\newblock {Space of K{\"{a}}hler metrics. V: K{\"{a}}hler quantization}.
\newblock In Xianzhe Dai and Xiaochun Rong, editors, {\em {Metric and
  differential geometry. The Jeff Cheeger anniversary volume. Selected papers
  based on the presentations at the international conference on metric and
  differential geometry, Tianjin and Beijing, China, May 11--15, 2009}}, volume
  297 of {\em Prog. Math.}, pages 19--41. Berlin: Springer, 2012.

\bibitem[Dar15]{dar:mabuchi}
Tam{\'{a}}s Darvas.
\newblock {The Mabuchi geometry of finite energy classes}.
\newblock {\em Adv. Math.}, 285:182--219, 2015.

\bibitem[DM26]{dar:mccleerey}
Tam{\'a}s Darvas and Nicholas McCleerey.
\newblock Lines in the space of {K{\"a}hler} metrics.
\newblock {\em Math. Ann.}, 396(2):25, 2026.
\newblock Id/No 36.

\bibitem[Don99]{donaldson:symmetric}
S.~K. Donaldson.
\newblock {Symmetric spaces, K{\"{a}}hler geometry and Hamiltonian dynamics}.
\newblock In Ya. Eliashberg, D.~Fuchs, T.~Ratiu, and A.~Weinstein, editors,
  {\em {Northern California symplectic geometry seminar}}, volume 196 of {\em
  Transl., Ser. 2, Am. Math. Soc.}, pages 13--33. Providence, RI: American
  Mathematical Society, 1999.

\bibitem[Fin25a]{finski:dp}
Siarhei Finski.
\newblock {Geometry at infinity of the space of K{\"{a}}hler potentials and
  asymptotic properties of filtrations}.
\newblock {\em J. Reine Angew. Math.}, 818:115--164, 2025.

\bibitem[Fin25b]{finski:sectionrings}
Siarhei Finski.
\newblock {Submultiplicative norms and filtrations on section rings}.
\newblock {\em Proc. Lond. Math. Soc. (3)}, 131(2):e70077, 2025.
\newblock 47 pp.

\bibitem[Fin26]{finski:wzw}
Siarhei Finski.
\newblock About {Wess}-{Zumino}-{Witten} equation and {Harder}-{Narasimhan}
  potentials.
\newblock Preprint, {arXiv}:2407.06034 [math.{DG}] (2026), 2026.

\bibitem[Mab87]{mabuchi}
Toshiki Mabuchi.
\newblock {Some symplectic geometry on compact K{\"{a}}hler manifolds. I}.
\newblock {\em Osaka J. Math.}, 24:227--252, 1987.

\bibitem[PS07]{ps:geodesics}
Duong~H. Phong and Jacob Sturm.
\newblock {Test configurations for $k$-stability and geodesic rays}.
\newblock {\em J. Symplectic Geom.}, 5(2):221--247, 2007.

\bibitem[Reb21]{reb:1}
R{\'{e}}mi Reboulet.
\newblock {The asymptotic Fubini-Study operator over general non-Archimedean
  fields}.
\newblock {\em Math. Z.}, 299(3-4):2341--2378, 2021.

\bibitem[Reb22]{reb:2}
R{\'{e}}mi Reboulet.
\newblock {Plurisubharmonic geodesics in spaces of non-Archimedean metrics of
  finite energy}.
\newblock {\em J. Reine Angew. Math.}, 793:59--103, 2022.

\bibitem[Reb23]{reb:3}
R{\'{e}}mi Reboulet.
\newblock {The space of finite-energy metrics over a degeneration of complex
  manifolds}.
\newblock {\em J. {\'{E}}c. Polytech., Math.}, 10:659--701, 2023.

\bibitem[Reb26]{reb:asympt_na}
R{\'e}mi Reboulet.
\newblock Filtrations and asymptotic geometry of non-{Archimedean} norms on
  section rings.
\newblock Preprint, {arXiv}:2508.16322 [math.{AG}] (2026), 2026.

\bibitem[RWN25]{reb:wn}
R{\'{e}}mi Reboulet and David Witt~Nystr{\"{o}}m.
\newblock {Infinite-dimensional flats in the space of positive metrics on an
  ample line bundle}.
\newblock {\em Int. Math. Res. Not.}, 2025(22):rnaf342, 2025.
\newblock 17 pp.

\bibitem[Wu23]{wu:flats1}
Kuang-Ru Wu.
\newblock A {Wess}-{Zumino}-{Witten} type equation in the space of {K{\"a}hler}
  potentials in terms of {Hermitian}-{Yang}-{Mills} metrics.
\newblock {\em Anal. PDE}, 16(2):341--366, 2023.

\bibitem[Wu26]{wu:flats2}
Kuang-Ru Wu.
\newblock A potential theory for the {Wess}-{Zumino}-{Witten} equation in the
  space of {K{\"a}hler} potentials.
\newblock {\em Bull. Lond. Math. Soc.}, 58(5):21, 2026.
\newblock Id/No e70385.

\end{thebibliography}

\end{document}